\documentclass[11pt,oneside,english]{amsart}
\usepackage[T1]{fontenc}
\usepackage[latin9]{inputenc}
\usepackage{babel}
\usepackage{amstext}
\usepackage{amsthm}
\usepackage{amssymb}
\usepackage[unicode=true,pdfusetitle,
 bookmarks=true,bookmarksnumbered=false,bookmarksopen=false,
 breaklinks=false,pdfborder={0 0 1},backref=false,colorlinks=false]
 {hyperref}

\makeatletter
\numberwithin{equation}{section}
\theoremstyle{plain}
\newtheorem{conjecture}{\protect\conjecturename}[section]
\theoremstyle{plain}
\newtheorem{thm}{\protect\theoremname}[section]
\theoremstyle{plain}
\newtheorem{lem}{\protect\lemmaname}[section]
\theoremstyle{plain}
\newtheorem{prop}{\protect\propositionname}[section]

\usepackage{textcomp}

\usepackage{listings}
\usepackage{xcolor}

\lstdefinelanguage{Maple}{
  morekeywords={proc,local,for,to,do,end,while,if,then,elif,else,error,
    printf,print,restart,seq,add,expand,diff,degree,coeff,eval,subs,min,max},
  sensitive=true,
  morecomment=[l]{\#},
  morestring=[b]",
  alsoletter={_}
}

\makeatother

\providecommand{\conjecturename}{Conjecture}
\providecommand{\lemmaname}{Lemma}
\providecommand{\propositionname}{Proposition}
\providecommand{\theoremname}{Theorem}

\begin{document}
\title[On a conjecture of Aygin and Saunders ]{Proof of a conjecture of Aygin and Saunders on an inequality for Cranks
modulo 15}
\author{Bing He }
\address{School of Mathematics and Statistics, HNP-LAMA, Central South University
\\
Changsha 410083, Hunan, People's Republic of China}
\email{yuhelingyun@foxmail.com; yuhe123456@foxmail.com}
\keywords{Integer partition; crank; inequality; modular transformation; exact
verification}
\subjclass[2000]{Primary 11P82; Secondary 11P83, 11F20, 05A17}
\begin{abstract}
Let $p(n)$ and $M(r,L;n)$ denote the number of partitions of $n$
and the number of partitions of $n$ with crank congruent to $r$
modulo $L,$ respectively. Recently, Aygin and Saunders proposed the
conjecture that for all $n\geq1,$
\[
\sum_{r=3}^{7}M(r,15;n)\leq\frac{p(n)}{3},
\]
with equality if and only if $n=3.$ In this paper, we prove this
conjecture. Our proof uses a generating function for the difference
$p(n)-3\sum_{r=3}^{7}M(r,15;n),$ uniform transformation estimates
for the relevant crank generating functions on Farey arcs, evaluation
of the resulting polar integrals, and an exact integer verification
for the remaining finite range.
\end{abstract}

\maketitle

\section{Introduction}

A partition of a positive integer $n$ is a non-increasing sequence
$\lambda_{1}\geq\lambda_{2}\geq\ldots\geq\lambda_{l}$ of positive
integers such that 
\[
n=\lambda_{1}+\lambda_{2}+\cdots+\lambda_{l}.
\]
 Let $p(n)$ be the number of integer partitions of a positive integer
$n$ with $p(0):=1.$ The generating function for $p(n)$ is 
\begin{equation}
\sum_{n\geq0}p(n)q^{n}=\frac{1}{(q;q)_{\infty}},\label{eq:1-2}
\end{equation}
where $(z;q)_{\infty}$ is the $q$-shifted factorial given by \cite{GR}
\[
(z;q)_{\infty}:=\prod_{j\geq0}(1-zq^{j}),\;|q|<1.
\]
The celebrated Ramanujan partition congruences 
\begin{align}
p(5n+4) & \equiv0(\bmod\:5),\label{eq:2-1}\\
p(7n+5) & \equiv0(\bmod\:7),\label{eq:2-2}\\
p(11n+6) & \equiv0(\bmod\:11)\label{eq:2-3}
\end{align}
play an important role in the theory of partitions. To give an explanation
of the Ramanujan partition congruences \eqref{eq:2-1}, \eqref{eq:2-2}
and \eqref{eq:2-3}, Dyson \cite{D} introduced the partition statistic
``rank'', defined as the largest part minus the number of parts,
and conjectured that the partitions of $5n+4$ classified by their
rank modulo 5 split into five sets of equal cardinality $p(5n+4)/5.$
He conjectured analogously that the partitions of $7n+5,$ classified
by rank, split into seven sets of equal cardinality $p(7n+5)/7.$
Let $N(m,n)$ be the number of partitions of $n$ whose rank is $m.$
A generating function for $N(m,n)$ is as follows \cite{D}:
\[
\sum_{n\geq0}\sum_{m=-\infty}^{\infty}N(m,n)z^{m}q^{n}=\sum_{n\geq0}\frac{q^{n^{2}}}{(zq;q)_{n}(z^{-1}q;q)_{n}},
\]
where
\[
(\zeta;q)_{0}:=1,\quad(\zeta;q)_{n}:=\prod_{k=1}^{n}(1-\zeta q^{k-1}),\;n\geq1.
\]
Let $N(r,m,n)$ be the number of partitions of $n$ whose rank is
congruent to $r$ modulo $m.$ A.O.L. Atkin and H.P.F. Swinnerton-Dyer
\cite{ASD} proved the Dyson conjectures by using the generating functions
of the rank difference $N(s,l,ln+d)-N(t,l,ln+d)$ with $l=5,7$ and
$0\leq d,s,t<l.$ In particular, they proved that
\[
N(r,5,5n+4)=\frac{p(5n+4)}{5},\quad0\leq r\leq4,
\]
and
\[
N(r,7,7n+5)=\frac{p(7n+5)}{7},\quad0\leq r\leq6.
\]

The rank, however, cannot supply a combinatorial explanation of the
Ramanujan congruence \eqref{eq:2-3}. In \cite{D} Dyson conjectured
another partition statistic, the ``crank'', which gives a combinatorial
interpretation of the partition function modulo 11. Andrews and Garvan
\cite{AG} discovered this partition statistic. For $n>1,$ let $M(m,n)$
denote the number of partitions of $n$ whose crank is $m,$ and for
$n\leq1$ set 
\[
M(m,n)=\begin{cases}
-1, & \mathrm{if}\;(m,n)=(0,1),\\
1, & \mathrm{if}\;(m,n)=(0,0),(1,1),(-1,1),\\
0, & \mathrm{otherwise}.
\end{cases}
\]
The generating function for $M(m,n)$ is 
\begin{equation}
C(x;q)=\frac{E(q)}{(xq;q)_{\infty}(x^{-1}q;q)_{\infty}}=\sum_{n\ge0}\sum_{m\in\mathbb{Z}}M(m,n)x^{m}q^{n},\label{eq:crank}
\end{equation}
where 
\begin{equation}
E(q)=(q;q)_{\infty}.\label{eq:1-1}
\end{equation}
For $L\geq1,$let 
\[
M(r,L;n):=\sum_{m\equiv r(\bmod L)}M(m,n)
\]
 be the number of partitions of $n$ with crank congruent to $r$
modulo $L.$ In \cite{AG}, Andrews and Garvan proved that 
\[
M(m,11;11n+6)=\frac{p(11n+6)}{11},\quad0\leq m\leq10.
\]
A systematic account of ranks and cranks can be found in Chapters
2, 3, and 4 of Ramanujan\textquoteright s Lost Notebook \cite{AB}.

Inequalities involving linear combinations of ranks or cranks and
$p(n)$ have become an interesting topic in the theory of partitions.
In \cite{AC} Aygin and Chan presented explicit expressions for the
generating functions of certain combinations of three ranks and three
cranks in terms of eta quotients, and compared these combinations
with $p(n)$ by using the periodicity of signs of the eta quotients.
At the end of that paper, they \cite[Conjecture 8.1]{AC} proposed
18 inequalities of such type as a conjecture. In \cite{FXZ} Fan,
Xia, and Zhao proved the first 6 inequalities by applying the generating
functions. Later, Yao \cite{Y} confirmed that the remaining 12 inequalities
hold for sufficiently large $n.$ In 2024, the author, Li, and Cao
\cite{HLC} studied similar comparisons for cranks modulo 9 by using
a modified version of the circle method.

Recently, Aygin and Saunder \cite{AS} expressed the generating function
of the combination of cranks belonging to congruence classes 3, 4,
5, 6, and 7 modulo 15 in terms of the Eisenstein series, by observing
that this generating function is a weight 1 modular form on $\Gamma_{0}(225)$
with a non-trivial primitive Dirichlet character modulo 3. At the
end of \cite[Section 1]{AS}, they proposed the following conjecture.
\begin{conjecture}
\label{c1.1} For every positive integer $n$ we have\footnote{For $n=3,$ we have
\[
\sum_{r=3}^{7}M(r,15;3)=1=p(3)/3.
\]
Thus, we modify the conjecture here.} 
\begin{equation}
\sum_{r=3}^{7}M(r,15;n)\leq\frac{p(n)}{3},\label{eq:1-3}
\end{equation}
with equality if and only if $n=3.$
\end{conjecture}
To our best knowledge, no proof of Conjecture \ref{c1.1} appears
in the literature.

In this paper, we shall supply a proof of this conjecture.
\begin{thm}
\label{t1} Conjecture \ref{c1.1} is true.
\end{thm}
Set 
\[
d(n):=p(n)-3\sum_{r=3}^{7}M(r,15;n).
\]
In Section \ref{sec:Auxiliary} we derive a convenient generating
function for $d(n)$ and establish uniform transformation bounds for
the relevant crank generating functions on Farey arcs. In Section
\ref{sec:Proof} we combine these estimates with an exact finite verification
for the remaining range $1\leq n\leq10000$ to conclude the proof.
More precisely, in Subsection 3.1 we use the Farey-arc estimates to
prove that $d(n)>0$ for all $\ensuremath{n\ge10000},$ and in Section
3.2 we verify by exact integer arithmetic that $d(n)\ge0$ for $\ensuremath{0\le n\le10000},$
with equality only at $\ensuremath{n=3}.$

\section{\label{sec:Auxiliary} Auxiliary results}

In this section we collect the auxiliary results needed for the proof
of Theorem \ref{t1}. In Subsection 2.1 we derive a convenient generating
function for $d(n)$ and reduce it to a finite combination of crank
generating functions evaluated at primitive roots of unity. In Subsection
2.2 we give uniform transformation estimates for these crank generating
functions on Farey arcs. In Subsection 2.3 we evaluate the resulting
polar integrals and estimate the tails.

\subsection{A generating function for $d(n)$}

For $n\geq0,$ define
\begin{equation}
d(n):=p(n)-3\sum_{r=3}^{7}M(r,15;n),\qquad d(0):=1.\label{eq:d}
\end{equation}
 Set 
\[
\mathcal{H}(q):=\sum_{n\ge0}d(n)q^{n}.
\]

\begin{lem}
\label{lem:root} With $w_{j}$ defined by 
\begin{equation}
w_{j}=-\frac{2}{5}\sum_{r=3}^{7}\cos\frac{2\pi rj}{15},\label{eq:w}
\end{equation}
one has 
\begin{equation}
\mathcal{H}(q)=\sum_{j=1}^{7}w_{j}C(\zeta^{j};q),\qquad\ensuremath{\zeta=e^{2\pi i/15}}.\label{eq:H}
\end{equation}
 Moreover, 
\begin{equation}
w_{3}=w_{6}=0,\qquad w_{1}=\frac{\sqrt{3}}{10\sin(\pi/15)},\qquad\sum_{j=1}^{7}|w_{j}|\le14.\label{eq:wprops}
\end{equation}
 Consequently, the nonzero terms in \eqref{eq:H} involve only primitive
roots of orders $15$ and $\ensuremath{3},$ namely 
\begin{equation}
(a,c)=(1,15),(2,15),(4,15),(7,15),(1,3).\label{eq:pairs}
\end{equation}
\end{lem}
\begin{proof}
We proceed in several steps.

\medskip\noindent\textbf{Step 1: the \(j=0\) term cancels.} For $\ensuremath{r\in\mathbb{Z}},$
the orthogonality relation 
\[
\frac{1}{15}\sum_{j=0}^{14}\zeta^{j(m-r)}=\mathbf{1}_{m\equiv r\pmod{15}}
\]
 together with \eqref{eq:crank} gives 
\[
\sum_{n\ge0}\sum_{r=3}^{7}M(r,15;n)q^{n}=\frac{1}{15}\sum_{j=0}^{14}\Bigl(\sum_{r=3}^{7}\zeta^{-jr}\Bigr)C(\zeta^{j};q).
\]
Hence, by \eqref{eq:d}, 
\begin{equation}
\mathcal{H}(q)=P(q)-\frac{1}{5}\sum_{j=0}^{14}\Bigl(\sum_{r=3}^{7}\zeta^{-jr}\Bigr)C(\zeta^{j};q),\label{eq:Hstep1}
\end{equation}
where 
\[
P(q):=\frac{1}{(q;q)_{\infty}}.
\]

At $j=0$ we have $\sum_{r=3}^{7}\zeta^{-0\cdot r}=5$ and $\ensuremath{C(1;q)=P(q)},$
so the $j=0$ contribution to \eqref{eq:Hstep1} is 
\[
\frac{1}{5}\cdot5\cdot P(q)=P(q).
\]
Thus 
\begin{equation}
\mathcal{H}(q)=-\frac{1}{5}\sum_{j=1}^{14}\Bigl(\sum_{r=3}^{7}\zeta^{-jr}\Bigr)C(\zeta^{j};q).\label{eq:Hstep2}
\end{equation}

\medskip\noindent\textbf{Step 2: pairing \(j\) with \(15-j\).} The
product expression in \eqref{eq:crank} shows that the denominator
\[
(xq;q)_{\infty}(x^{-1}q;q)_{\infty}
\]
is invariant under $\ensuremath{x\mapsto x^{-1}}.$ Therefore 
\begin{equation}
C(x;q)=C(x^{-1};q),\label{eq:sym}
\end{equation}
and in particular $\ensuremath{C(\zeta^{15-j};q)=C(\zeta^{-j};q)=C(\zeta^{j};q)}.$
Also, since $\ensuremath{\zeta^{15}=1},$ we have 
\[
\zeta^{-(15-j)r}=\zeta^{-15r}\zeta^{jr}=\zeta^{jr}=\overline{\zeta^{-jr}}.
\]
 Hence, for $\ensuremath{1\le j\le7},$ 
\[
\Bigl(\sum_{r=3}^{7}\zeta^{-jr}\Bigr)C(\zeta^{j};q)+\Bigl(\sum_{r=3}^{7}\zeta^{-(15-j)r}\Bigr)C(\zeta^{15-j};q)=2\Re\Bigl(\sum_{r=3}^{7}\zeta^{-jr}\Bigr)C(\zeta^{j};q).
\]
Note that 
\[
\Re\Bigl(\sum_{r=3}^{7}\zeta^{-jr}\Bigr)=\sum_{r=3}^{7}\cos\frac{2\pi jr}{15},
\]
Substituting this into \eqref{eq:Hstep2} yields 
\[
\mathcal{H}(q)=-\frac{1}{5}\sum_{j=1}^{7}2\Bigl(\sum_{r=3}^{7}\cos\frac{2\pi jr}{15}\Bigr)C(\zeta^{j};q)=\sum_{j=1}^{7}w_{j}C(\zeta^{j};q),
\]
 with $w_{j}$ as in \eqref{eq:w}. This proves \eqref{eq:H}.

\medskip\noindent\textbf{Step 3: proving \eqref{eq:wprops}.}  As
$r$ runs through $\ensuremath{3,4,5,6,7},$ the residues $r\bmod5$
run through $\ensuremath{3,4,0,1,2},$ i.e. a complete residue system
modulo $\ensuremath{5}.$ Therefore 
\[
\sum_{r=3}^{7}\cos\frac{2\pi r}{5}=\Re\sum_{k=0}^{4}e^{2\pi ik/5}=0,
\]
 because $\sum_{k=0}^{4}e^{2\pi ik/5}=0$ for the primitive fifth
root of unity. Hence $\ensuremath{w_{3}=0}.$

 Since $2$ is invertible modulo $\ensuremath{5},$ the residues
$2r\bmod5$ again run through a complete residue system modulo $\ensuremath{5},$
so 
\[
\sum_{r=3}^{7}\cos\frac{4\pi r}{5}=0,
\]
 and $\ensuremath{w_{6}=0}.$

Put 
\[
S:=\sum_{r=3}^{7}\cos\frac{2\pi r}{15}.
\]
 Since $\zeta$ is a primitive $15$-th root of unity, 
\[
\sum_{r=1}^{14}\cos\frac{2\pi r}{15}=\Re\sum_{r=1}^{14}\zeta^{r}=\Re(-1)=-1.
\]
 By the symmetry $\ensuremath{\cos\frac{2\pi r}{15}=\cos\frac{2\pi(15-r)}{15}},$
the terms pair up, so 
\[
2\sum_{r=1}^{7}\cos\frac{2\pi r}{15}=-1,\qquad\text{i.e.}\qquad\sum_{r=1}^{7}\cos\frac{2\pi r}{15}=-\frac{1}{2}.
\]
 Therefore, 
\[
S=-\frac{1}{2}-\cos\frac{2\pi}{15}-\cos\frac{4\pi}{15}.
\]
  Now set $\ensuremath{\theta=\frac{\pi}{15}},$ so that $\ensuremath{\frac{\pi}{5}=3\theta}.$
Then 
\begin{equation}
w_{1}=\frac{1+2\cos2\theta+2\cos4\theta}{5}.\label{eq:w1b}
\end{equation}
We claim that 
\begin{equation}
1+2\cos2\theta+2\cos4\theta=\frac{\sin5\theta}{\sin\theta}.\label{eq:trigid}
\end{equation}
 Indeed, the product-to-sum identities give 
\[
2\sin\theta\cos2\theta=\sin3\theta-\sin\theta,\qquad2\sin\theta\cos4\theta=\sin5\theta-\sin3\theta.
\]
 Adding these two identities yields 
\[
2\sin\theta(\cos2\theta+\cos4\theta)=\sin5\theta-\sin\theta,
\]
 which is exactly \eqref{eq:trigid}. Since $\ensuremath{\theta=\frac{\pi}{15}},$
we have  
\[
\frac{\sin5\theta}{\sin\theta}=\frac{\sin(\pi/3)}{\sin(\pi/15)}=\frac{\sqrt{3}}{2\sin(\pi/15)}.
\]
Substituting this into \eqref{eq:w1b} gives 
\[
w_{1}=\frac{\sqrt{3}}{10\sin(\pi/15)}.
\]
 This proves the second identity in \eqref{eq:wprops}.

From \eqref{eq:w}, we obtain
\[
|w_{j}|=\frac{2}{5}\Bigl|\sum_{r=3}^{7}\cos\frac{2\pi jr}{15}\Bigr|\le\frac{2}{5}\sum_{r=3}^{7}\Bigl|\cos\frac{2\pi jr}{15}\Bigr|\le\frac{2}{5}\cdot5=2.
\]
 Summing over $j=1,\dots,7$ gives 
\[
\sum_{j=1}^{7}|w_{j}|\le7\cdot2=14.
\]
 This proves the third identity in \eqref{eq:wprops}.

\medskip\noindent\textbf{Step 4: the nonzero terms and the pairs \((a,c)\).}
We have shown $\ensuremath{w_{3}=w_{6}=0}.$ For $\ensuremath{j=1,2,4,5,7},$
the corresponding root $\zeta^{j}$ reduces to 
\[
\zeta^{1}=e^{2\pi i/15},\quad\zeta^{2}=e^{4\pi i/15},\quad\zeta^{4}=e^{8\pi i/15},\quad\zeta^{5}=e^{2\pi i/3},\quad\zeta^{7}=e^{14\pi i/15},
\]
 so the pairs $(a,c)$ with $\zeta^{j}=e^{2\pi ia/c}$ and $\gcd(a,c)=1$
are 
\[
(1,15),\ (2,15),\ (4,15),\ (1,3),\ (7,15).
\]
 These are exactly the primitive roots of orders $15$ and $3$ listed
in \eqref{eq:pairs}. This completes the proof.
\end{proof}

\subsection{Uniform transformation bounds on Farey arcs}

Fix $\ensuremath{n\ge1},$ put $\ensuremath{N=\lfloor\sqrt{n}\rfloor},$
and extract the coefficient of $q^{n}$ on the circle $\ensuremath{|q|=e^{-2\pi/n}}.$
We partition this circle into Farey arcs of order $\ensuremath{N}.$
An arc centered at a reduced fraction $h/k$ is parametrized by 
\begin{equation}
q=e^{2\pi i(h+iz)/k},\qquad z=\frac{k}{n}-ik\phi,\qquad1\le k\le N.\label{eq:arc}
\end{equation}

The fraction $0/1$ is counted once on the circle. If the neighboring
Farey denominators are $k_{-}$ and $\ensuremath{k_{+}},$ the endpoints
are 
\begin{equation}
\phi_{-}=-\frac{1}{k(k+k_{-})},\qquad\phi_{+}=\frac{1}{k(k+k_{+})}.\label{eq:endpoints}
\end{equation}
 Hence 
\begin{equation}
|\phi_{\pm}|\le\frac{1}{k(N+1)},\qquad T_{\pm}:=k|\phi_{\pm}|\ge\frac{1}{2N}\ge\frac{1}{2\sqrt{n}}.\label{eq:phi}
\end{equation}
 The number of arcs is $\ensuremath{1+\sum_{k=2}^{N}\varphi(k)\le n},$
where $\varphi$ denotes Euler's totient function.

Choose $h'$ with $\ensuremath{hh'\equiv-1\pmod k},$ taking $h'=0$
for $\ensuremath{h/k=0/1},$ and define 
\begin{equation}
Q=\exp\Bigl(\frac{2\pi ih'}{k}-\frac{2\pi}{kz}\Bigr).\label{eq:Q}
\end{equation}
Since $(\Re z)^{2}+(\Im z)^{2}<\frac{2}{n},$ we have 
\[
\frac{1}{k}\Re\frac{1}{z}\ge\frac{1}{2},\qquad|Q|\le e^{-\pi}.
\]

\begin{lem}
\label{lem:transform} For every pair in \eqref{eq:pairs}, the transformed
function $C(e^{2\pi ia/c};$ $e^{2\pi i(h+iz)/k})$ on each Farey
arc can be written as the sum of a remainder, bounded in absolute
value by $\ensuremath{20|z|^{-1/2}},$ and at most one term of the
form 
\begin{equation}
\gamma z^{-1/2}\exp\Bigl(-\frac{\pi z}{12k}+\frac{2\pi\delta}{kz}\Bigr).\label{eq:polar}
\end{equation}
 The possibilities for this term are exactly: \begin{center} \begin{tabular}{lll} \hline Condition & \(\delta\) & Coefficient bound\\ \hline \(c\mid k\) & \(1/24\) & \(|\gamma|\le5\)\\ \(c=15,\ ak\equiv\pm1\pmod{15}\) & \(19/1800\) & \(|\gamma|\le2\)\\ \hline \end{tabular} \end{center}
In all other cases there is no term \eqref{eq:polar}. At $\ensuremath{h/k=0/1},$
the pair $(a,c)=(1,15)$ has 
\[
\gamma=2\sin(\pi/15)>0.
\]
\end{lem}
\begin{proof}
We proceed the proof in five steps.

\medskip\noindent\textbf{Step 1: the eta-theta transformation.} Write
\[
\lambda=\Bigl\{\frac{ak}{c}\Bigr\},\qquad\xi=e^{-2\pi iah'/c}.
\]
 The transformation laws of the Dedekind eta function and the odd
Jacobi theta function, followed by an integral elliptic shift, give
\begin{equation}
C(e^{2\pi ia/c};q)=\varepsilon\,2\sin\frac{\pi a}{c}\,z^{-1/2}e^{-\pi z/(12k)}Q^{-\delta_{\lambda}}R_{\lambda,\xi}(Q),\label{eq:trans}
\end{equation}
where 
\begin{equation}
\delta_{\lambda}=\frac{1}{24}-\frac{\lambda}{2}+\frac{\lambda^{2}}{2}=\frac{12\lambda^{2}-12\lambda+1}{24},\qquad|\varepsilon|=1,\label{eq:delta}
\end{equation}
 and 
\begin{equation}
R_{\lambda,\xi}(Q)=\frac{(Q;Q)_{\infty}}{(\xi Q^{\lambda};Q)_{\infty}(\xi^{-1}Q^{1-\lambda};Q)_{\infty}}.\label{eq:R}
\end{equation}
 Fractional powers use 
\[
\log Q=\frac{2\pi ih'}{k}-\frac{2\pi}{kz}.
\]
 For completeness, in the theta transformation the new argument is
\[
i(a/c)/z=(ak/c)\tau'-(a/c)h',\qquad\tau'=h'/k+i/(kz).
\]
 Removing the integer part of $ak/c$ by the elliptic transformation
leaves $\ensuremath{\lambda\tau'-(a/c)h'}.$ Jacobi's triple product
then gives \eqref{eq:trans}; the resulting power of $Q$ is 
\[
-\frac{1}{24}+\frac{\lambda}{2}-\frac{\lambda^{2}}{2}=-\delta_{\lambda}.
\]
 These standard transformations are also used in \cite{Z}; the calculation
does not assume that $c$ is prime.

\medskip\noindent\textbf{Step 2: the case \(\lambda=0\).} If $\ensuremath{\lambda=0},$
then $\ensuremath{c|ak},$ and since $\ensuremath{\gcd(a,c)=1},$
this is equivalent to $\ensuremath{c|k}.$ The constant term of $R_{0,\xi}$
is 
\[
\frac{1}{(1-\xi)\cdot1}=\frac{1}{1-\xi},
\]
 so $\delta=1/24$ and 
\[
|\gamma|=\frac{\sin(\pi a/c)}{|\sin(\pi ah'/c)|}\le\frac{1}{\sin(\pi/15)}<5,
\]
 because $\ensuremath{ah'\not\equiv0\pmod c}.$ All remaining exponents
in $R_{0,\xi}$ are positive integers.

\medskip\noindent\textbf{Step 3: the case \(0<\lambda<1\).} Here
the constant term of $R_{\lambda,\xi}$ is $\ensuremath{1}.$ Among
the possible fractions with denominator $3$ or $\ensuremath{15},$
we compute 
\[
\delta_{1/15}=\delta_{14/15}=\frac{19}{1800}>0,
\]
 while 
\[
\delta_{1/3}=\delta_{2/3}=-\frac{5}{72}<0,\qquad\delta_{2/15}=\delta_{4/15}=\delta_{7/15}=\delta_{8/15}=\delta_{11/15}=\delta_{13/15}<0.
\]
 Thus $\delta_{\lambda}>0$ occurs only at $\ensuremath{\lambda=1/15,14/15},$
and in both cases $\ensuremath{\delta_{\lambda}=19/1800}.$ The smallest
nonconstant exponent is at least 
\[
\min(\lambda,1-\lambda)\ge\frac{1}{15}=\frac{120}{1800}>\frac{19}{1800}.
\]
 This proves the list of terms and the bound 
\[
|\gamma|=2\sin(\pi a/c)\le2.
\]

\medskip\noindent\textbf{Step 4: the remainder.} Put $\ensuremath{\rho_{0}=e^{-\pi}},$
and for $0<\rho\le\rho_{0}$ set 
\[
U(\rho)=\prod_{m\ge1}(1+\rho^{m}),\qquad D_{\lambda}(\rho)=\prod_{m\ge0}\frac{1}{(1-\rho^{m+\lambda})(1-\rho^{m+1-\lambda})}.
\]
 For $\ensuremath{1/15\le\lambda\le14/15},$ 
\begin{equation}
U(\rho)D_{\lambda}(\rho)\le\frac{\exp\{\rho/(1-\rho)+2\rho/(1-\rho)^{2}\}}{(1-\rho^{1/15})(1-\sqrt{\rho})}<8.\label{eq:UD}
\end{equation}
 Indeed, one of $\lambda,1-\lambda$ is at least $\ensuremath{1/2},$
both are at least $\ensuremath{1/15},$ and the remaining denominator
factors are bounded using 
\[
E(\rho)\ge\exp\{-\rho/(1-\rho)^{2}\}.
\]
 All these upper bounds are increasing in $\ensuremath{\rho},$ so
evaluation at $\rho_{0}=e^{-\pi}$ suffices. Numerically, 
\[
\frac{e^{0.045+0.094}}{(1-e^{-\pi/15})(1-e^{-\pi/2})}\approx\frac{1.1497}{0.189\cdot0.792}\approx7.68<8.
\]

If $\ensuremath{\delta_{\lambda}\le0},$ then $\ensuremath{|Q|^{-\delta_{\lambda}}\le1},$
and \eqref{eq:UD} directly bounds 
\[
|Q^{-\delta_{\lambda}}R_{\lambda,\xi}(Q)|\le U(\rho)D_{\lambda}(\rho)<8.
\]
 Multiplying by $2\sin(\pi a/c)\le2$ gives a remainder $\ensuremath{<16}.$

If $\ensuremath{\delta_{\lambda}>0},$ subtract the constant term.
The nonconstant coefficient majorant is $\ensuremath{UD_{\lambda}-1},$
whose exponents are all at least $\ensuremath{1/15}.$ Thus 
\[
\rho^{-\delta_{\lambda}}(UD_{\lambda}-1)\le\rho_{0}^{-19/1800}(8-1)<10.
\]
 Multiplying by $2$ gives a remainder $\ensuremath{<20}.$

For $\ensuremath{\lambda=0},$ we use $|1-\xi|>0.4$ and $\ensuremath{U(\rho)/E(\rho)^{2}<1.16}.$
After subtracting the polar contribution $\ensuremath{Q^{-1/24}(1-\xi)^{-1}},$
equivalently, after subtracting $(1-\xi)^{-1}$ from $R_{0,\xi}(Q)$
before multiplying by $\ensuremath{Q^{-1/24}},$ the remainder is
\[
Q^{-1/24}\left(R_{0,\xi}(Q)-\frac{1}{1-\xi}\right).
\]
Since the nonconstant terms in $R_{0,\xi}(Q)$ start with $\ensuremath{Q},$
this remainder is $\ensuremath{O(Q^{23/24})}.$ Hence, for $\ensuremath{0<\rho\le\rho_{0}=e^{-\pi}},$
\[
\left|Q^{-1/24}\left(R_{0,\xi}(Q)-\frac{1}{1-\xi}\right)\right|\le\rho_{0}^{23/24}\left(U(\rho)D_{0}(\rho)-1\right)\le\rho_{0}^{23/24}(1.16-1).
\]
Thus, the corresponding bound is 
\begin{equation}
\frac{\rho_{0}^{23/24}}{0.4}(1.16-1)<1..\label{eq:lambda0}
\end{equation}
Numerically, 
\[
\rho_{0}^{23/24}=e^{-23\pi/24}\approx0.049,
\]
 and 
\[
\frac{0.049\cdot0.16}{0.4}\approx0.0196<1.
\]
 Multiplying by $\ensuremath{2\sin(\pi a/c)\le2},$ and noting $\ensuremath{|e^{-\pi z/(12k)}|<1},$
proves the remainder bound $\ensuremath{20}.$

\medskip\noindent\textbf{Step 5: positivity at \(0/1\).} At $\ensuremath{h/k=0/1},$
we have $h'=0$ and $\ensuremath{\xi=1}$ and
\[
Q=\exp(-2\pi/z)\in(0,1)
\]
for $z=1/n>0$ on the arc. For the pair $\ensuremath{(a,c)=(1,15)},$
we have $\ensuremath{\lambda=1/15},$ and the relevant factor in \eqref{eq:R}
is 
\[
\mathcal{Z}:=R_{1/15,1}(Q)=\frac{(Q;Q)_{\infty}}{(Q^{1/15};Q)_{\infty}(Q^{14/15};Q)_{\infty}}.
\]
 Since $\ensuremath{0<Q<1},$ every factor $1-Q^{m}$ is positive,
so $\ensuremath{\mathcal{Z}>0}.$ Moreover, 
\[
2\sin(\pi/15)>0,\qquad z^{-1/2}>0,\qquad e^{-\pi z/12}>0,\qquad Q^{-19/1800}>0,
\]
and the transformation unit $\varepsilon$ equals $1$ in this case.
Therefore the leading coefficient is positive and equals $\ensuremath{2\sin(\pi/15)}.$
This completes the proof.
\end{proof}

\subsection{Evaluation of the polar integrals}

Put $D=24n-1.$ For a polar term with parameters $\ensuremath{k,\delta},$
define 
\begin{equation}
x=\frac{k}{n},\qquad a=\frac{2\pi(n-1/24)}{k},\qquad b=\frac{2\pi\delta}{k}.\label{eq:params}
\end{equation}
 The coefficient integral of the polar term 
\[
\gamma z^{-1/2}\exp\Bigl(-\frac{\pi z}{12k}+\frac{2\pi\delta}{kz}\Bigr)
\]
 in the extraction of the coefficient of $\ensuremath{q^{n}},$ apart
from the unit phase $e^{-2\pi inh/k}$ and the coefficient $\ensuremath{\gamma},$
is 
\begin{equation}
\frac{1}{k}\int_{-T_{+}}^{T_{-}}(x+iy)^{-1/2}\exp\Bigl(a(x+iy)+\frac{b}{x+iy}\Bigr)\,dy.\label{eq:coeffint}
\end{equation}
 In particular, the factor $e^{-\pi z/(12k)}$ has been absorbed exactly
into $\ensuremath{a}.$
\begin{lem}
\label{lem:polar} The full vertical-line integral is 
\begin{equation}
\frac{1}{k}\int_{-\infty}^{\infty}(x+iy)^{-1/2}\exp\Bigl(a(x+iy)+\frac{b}{x+iy}\Bigr)\,dy=\frac{4\sqrt{3}}{\sqrt{kD}}\cosh\Bigl(\frac{\pi\sqrt{2\delta D}}{\sqrt{3}\,k}\Bigr).\label{eq:fullint}
\end{equation}
 The difference between \eqref{eq:coeffint} and \eqref{eq:fullint}
has absolute value less than $1700\,n^{-1/4}.$
\end{lem}
\begin{proof}
We split the proof into four steps.

\medskip\noindent\textbf{Step 1: absorption of the exponential factor.}
On the Farey arc, 
\[
q=e^{2\pi i(h+iz)/k}=e^{2\pi ih/k}e^{-2\pi z/k},
\]
 so 
\[
q^{-n}=e^{-2\pi inh/k}e^{2\pi nz/k}.
\]
 Multiplying the polar term by $q^{-n}$ gives 
\[
z^{-1/2}\exp\Bigl(\Bigl(\frac{2\pi n}{k}-\frac{\pi}{12k}\Bigr)z+\frac{2\pi\delta}{kz}\Bigr)=z^{-1/2}\exp\Bigl(az+\frac{b}{z}\Bigr),
\]
 with $a$ and $b$ as in \eqref{eq:params}. Indeed, 
\[
\frac{2\pi n}{k}-\frac{\pi}{12k}=\frac{2\pi}{k}\Bigl(n-\frac{1}{24}\Bigr)=a.
\]
 This proves the assertion preceding \eqref{eq:coeffint}.

\medskip\noindent\textbf{Step 2: the full vertical-line integral.}
The integrals over infinite vertical lines are understood as improper
oscillatory integrals. The Laplace inversion identity 
\begin{equation}
\frac{1}{2\pi i}\int_{x-i\infty}^{x+i\infty}s^{-1/2}e^{as+b/s}\,ds=\frac{1}{\sqrt{\pi a}}\cosh(2\sqrt{ab}),\;a>0,b\geq0\label{eq:laplace}
\end{equation}
 follows by expanding $e^{b/s}$ and using 
\[
\Gamma(m+1/2)=\frac{(2m)!\sqrt{\pi}}{4^{m}m!},
\]
or by the usual inverse Laplace transform. Since $s=x+iy$ and $\ensuremath{ds=i\,dy},$
\[
\frac{1}{k}\int_{-\infty}^{\infty}(x+iy)^{-1/2}e^{a(x+iy)+b/(x+iy)}\,dy=\frac{2\pi}{k}\cdot\frac{1}{\sqrt{\pi a}}\cosh(2\sqrt{ab}).
\]
 Now 
\[
a=\frac{2\pi(n-1/24)}{k}=\frac{\pi D}{12k},
\]
 so 
\[
\sqrt{\pi a}=\sqrt{\frac{\pi^{2}D}{12k}}=\frac{\pi\sqrt{D}}{\sqrt{12k}},
\]
 and 
\[
\frac{2\pi}{k}\cdot\frac{1}{\sqrt{\pi a}}=\frac{2\pi}{k}\cdot\frac{\sqrt{12k}}{\pi\sqrt{D}}=\frac{4\sqrt{3}}{\sqrt{kD}}.
\]
 Also, 
\[
2\sqrt{ab}=2\sqrt{\frac{\pi D}{12k}\cdot\frac{2\pi\delta}{k}}=\frac{\pi\sqrt{2\delta D}}{\sqrt{3}\,k}.
\]
 Substituting these into \eqref{eq:laplace} gives \eqref{eq:fullint}.

\medskip\noindent\textbf{Step 3: tail estimates.} Set 
\[
T=\frac{1}{2\sqrt{n}},\qquad g(y)=(x+iy)^{-1/2}e^{b/(x+iy)}.
\]
 For $\ensuremath{y\ge T},$ we have 
\[
\Re\frac{1}{x+iy}=\frac{x}{x^{2}+y^{2}}\le\frac{x}{y^{2}}\le\frac{k/n}{1/(4n)}=4k.
\]
 Hence 
\[
b\Re\frac{1}{x+iy}\le8\pi\delta\le\frac{\pi}{3},
\]
 because $\ensuremath{\delta\le1/24}.$ Consequently, 
\[
|g(y)|\le y^{-1/2}e^{\pi/3},
\]
 and, since 
\[
g'(y)=-\frac{i}{2}(x+iy)^{-3/2}e^{b/(x+iy)}-ib(x+iy)^{-5/2}e^{b/(x+iy)},
\]
 we obtain 
\[
|g'(y)|\le\Bigl(\frac{1}{2}y^{-3/2}+by^{-5/2}\Bigr)e^{\pi/3}.
\]

Integration by parts against $e^{iay}$ bounds either tail by 
\begin{equation}
\frac{e^{ax+\pi/3}}{a}\Bigl(2T^{-1/2}+\frac{2b}{3}T^{-3/2}\Bigr).\label{eq:tailbound}
\end{equation}
 Indeed, the boundary term contributes $\ensuremath{|g(T)|/a},$ and
the integral of $|g'|$ contributes 
\[
\frac{1}{a}\int_{T}^{\infty}|g'(y)|\,dy\le\frac{e^{\pi/3}}{a}\Bigl(T^{-1/2}+\frac{2b}{3}T^{-3/2}\Bigr).
\]
 Both actual endpoints satisfy $\ensuremath{T_{\pm}\ge T},$ and the
negative tail has the same bound.

Since 
\[
ax=\frac{\pi D}{12k}\cdot\frac{k}{n}=\frac{\pi(24n-1)}{12n}<2\pi,
\]
 and 
\[
ak=\frac{\pi D}{12}>6n
\]
 for $\ensuremath{n\ge1},$ and 
\[
b=\frac{2\pi\delta}{k}\le\frac{\pi}{12k},
\]
 the sum of the two tails, including the factor $\ensuremath{1/k},$
is at most 
\[
\frac{2e^{7\pi/3}}{6n}\Bigl(2\sqrt{2}\,n^{1/4}+\frac{\pi\sqrt{2}}{9k}n^{3/4}\Bigr).
\]
 Here we used 
\[
T^{-1/2}=\sqrt{2}\,n^{1/4},\qquad T^{-3/2}=2\sqrt{2}\,n^{3/4}.
\]
 Since $n^{-3/4}\le n^{-1/4}$ for $\ensuremath{n\ge1},$ we obtain
\[
\frac{2e^{7\pi/3}}{6n}\Bigl(2\sqrt{2}\,n^{1/4}+\frac{\pi\sqrt{2}}{9k}n^{3/4}\Bigr)\le\frac{e^{7\pi/3}}{3}\Bigl(2\sqrt{2}+\frac{\pi\sqrt{2}}{9}\Bigr)n^{-1/4}.
\]
 Finally, 
\[
\frac{e^{7\pi/3}}{3}\Bigl(2\sqrt{2}+\frac{\pi\sqrt{2}}{9}\Bigr)\approx\frac{1520}{3}(0.943+0.164)\approx1683<1700.
\]
 This proves the tail bound.

\medskip\noindent\textbf{Step 4: justification of the integrations by parts.}
The function $g(y)$ tends to $0$ as $\ensuremath{|y|\to\infty},$
and $g'$ is absolutely integrable on either tail, because 
\[
\int_{T}^{\infty}\Bigl(\frac{1}{2}y^{-3/2}+by^{-5/2}\Bigr)dy<\infty.
\]
 Therefore the integrations by parts are justified and the estimate
\eqref{eq:tailbound} is valid. This concludes the proof.
\end{proof}

\section{\label{sec:Proof} Proof of Theorem \ref{t1}}

In this section we prove Theorem \ref{t1} in two complementary steps.
First, using the Farey-arc transformation estimates from Section \ref{sec:Auxiliary},
we derive an explicit asymptotic formula for $d(n)$ and show that
$d(n)>0$ for all $\ensuremath{n\ge10000}.$ Second, we verify the
remaining finite range $0\leq n\le10000$ by exact integer computation,
obtaining $d(n)\ge0$ with equality only at $\ensuremath{n=3}.$ Combining
these two parts completes the proof.

\subsection{An explicit estimate and positivity for large $n$}
\begin{prop}
\label{prop:large} For all integers $\ensuremath{n\ge1},$ put 
\[
D=24n-1,\qquad A_{n}=\frac{\pi\sqrt{19D}}{30\sqrt{3}},\qquad B_{n}=\frac{\pi\sqrt{D}}{18}.
\]
Then 
\begin{equation}
\Bigl|d(n)-\frac{12}{5\sqrt{D}}\cosh A_{n}\Bigr|\le300000n+110\sqrt{n}\,e^{B_{n}}.\label{eq:estimate}
\end{equation}
 In particular, $d(n)>0$ for every $\ensuremath{n\ge10000}.$
\end{prop}
\begin{proof}
We proceed the proof in several steps.

\medskip\noindent\textbf{Step 1: the total remainder.} By \eqref{eq:w}
and Lemma \ref{lem:transform}, on each Farey arc the transformed
function for each pair in \eqref{eq:pairs} is the sum of a remainder
bounded by $20|z|^{-1/2}$ and at most one polar term. Multiplying
by the weights $w_{j}$ and summing over $\ensuremath{j},$ the combined
remainder on an arc has absolute value at most 
\[
\sum_{j=1}^{7}|w_{j}|\cdot20|z|^{-1/2}\le14\cdot20|z|^{-1/2}=280|z|^{-1/2}.
\]
 Since $z=k/n-ik\phi$ and $\ensuremath{k\ge1},$ we have
\[
|z|^{2}=\frac{k^{2}}{n^{2}}+k^{2}\phi^{2}\ge\frac{1}{n^{2}},
\]
 so $\ensuremath{|z|\ge1/n},$ hence $\ensuremath{|z|^{-1/2}\le\sqrt{n}}.$

We extract the coefficient of $q^{n}$ on the circle $\ensuremath{|q|=e^{-2\pi/n}}.$
On this circle $\ensuremath{|q|^{-n}=e^{2\pi}},$ and the Farey arcs
have total length $1$ in the variable $\ensuremath{\phi}.$ Therefore
the total Cauchy coefficient integral of the remainders has absolute
value at most 
\begin{equation}
280\,e^{2\pi}\sqrt{n}<150000\sqrt{n}.\label{eq:rem1}
\end{equation}
 Indeed, $\ensuremath{280e^{2\pi}\approx280\cdot535.49\approx149937<150000}.$

\medskip\noindent\textbf{Step 2: the extension error of the polar integrals.}
On each arc the sum of the absolute values of the weighted polar coefficients
is at most 
\[
\sum_{j=1}^{7}|w_{j}||\gamma_{j}|\le14\cdot5=70.
\]
 There are at most $n$ arcs, and by Lemma \ref{lem:polar} the difference
between the truncated and the full polar integral for each term is
less than $\ensuremath{1700n^{-1/4}}.$ Hence the total extension
error is at most 
\begin{equation}
70\cdot n\cdot1700n^{-1/4}=119000n^{3/4}.\label{eq:rem2}
\end{equation}
 Since $n^{3/4}\le n$ and $\sqrt{n}\le n$ for $\ensuremath{n\ge1},$
the sum of \eqref{eq:rem1} and \eqref{eq:rem2} is at most 
\[
150000\sqrt{n}+119000n^{3/4}\le150000n+119000n=269000n<300000n.
\]
 This bounds the total remainder in \eqref{eq:estimate}.

\medskip\noindent\textbf{Step 3: the main term.} At $\ensuremath{k=1},$
the condition $c|k$ fails for $\ensuremath{c\in\{3,15\}},$ so no
term with $\delta=1/24$ occurs. The condition $\ensuremath{c=15},$
$ak\equiv\pm1\pmod{15}$ becomes $a\equiv\pm1\pmod{15}$ with $\ensuremath{a\in\{1,2,4,7\}};$
only $a=1$ qualifies. Thus only $(a,c)=(1,15)$ contributes a polar
term, with $\ensuremath{\delta=19/1800}.$

By Lemma \ref{lem:transform}, at $h/k=0/1$ this term has $\ensuremath{\gamma=2\sin(\pi/15)>0}.$
Its weighted coefficient is 
\[
w_{1}\cdot2\sin\frac{\pi}{15}=\frac{\sqrt{3}}{10\sin(\pi/15)}\cdot2\sin\frac{\pi}{15}=\frac{\sqrt{3}}{5}.
\]
 By \eqref{eq:fullint} with $k=1$ and $\ensuremath{\delta=19/1800},$
the full polar integral is 
\[
\frac{4\sqrt{3}}{\sqrt{D}}\cosh A_{n},\qquad A_{n}=\frac{\pi\sqrt{19D}}{30\sqrt{3}}.
\]
 Multiplying by the weight $\sqrt{3}/5$ gives exactly the positive
main term 
\begin{equation}
\frac{\sqrt{3}}{5}\cdot\frac{4\sqrt{3}}{\sqrt{D}}\cosh A_{n}=\frac{12}{5\sqrt{D}}\cosh A_{n}.\label{eq:mainterm}
\end{equation}

\medskip\noindent\textbf{Step 4: the secondary polar terms.} We claim
that every other polar integral has hyperbolic-cosine argument at
most $\ensuremath{B_{n}}.$

If $\ensuremath{\delta=1/24},$ then $c|k$ with $\ensuremath{c\in\{3,15\}},$
so $\ensuremath{k\ge3}.$ The argument is 
\[
\frac{\pi\sqrt{2\delta D}}{\sqrt{3}\,k}=\frac{\pi\sqrt{D/12}}{\sqrt{3}\,k}=\frac{\pi\sqrt{D}}{6k}\le\frac{\pi\sqrt{D}}{18}=B_{n}.
\]
 If $\ensuremath{\delta=19/1800},$ then $c=15$ and $\ensuremath{ak\equiv\pm1\pmod{15}}.$
Apart from the main term at $\ensuremath{k=1},$ we have $\ensuremath{k\ge2}.$
The argument is 
\[
\frac{\pi\sqrt{19D}}{30\sqrt{3}\,k}\le\frac{\pi\sqrt{19D}}{60\sqrt{3}}=\frac{A_{n}}{2}.
\]
 Now 
\[
\frac{A_{n}}{2}<B_{n}\iff\frac{\sqrt{19}}{60\sqrt{3}}<\frac{1}{18}\iff3\sqrt{19}<10\sqrt{3}\iff171<300,
\]
 which holds. Hence every secondary argument is at most $\ensuremath{B_{n}}.$

The total absolute contribution of the secondary polar terms is therefore
at most 
\[
70n\cdot\frac{4\sqrt{3}}{\sqrt{D}}\,e^{B_{n}}.
\]
 Since $D=24n-1\ge23n$ for $\ensuremath{n\ge1},$ 
\[
70n\cdot\frac{4\sqrt{3}}{\sqrt{D}}\le280\sqrt{\frac{3}{23}}\sqrt{n}<110\sqrt{n},
\]
 because $\ensuremath{280\sqrt{3/23}\approx101.1<110}.$ Thus 
\begin{equation}
\text{secondary contribution}<110\sqrt{n}\,e^{B_{n}}.\label{eq:secondary}
\end{equation}
 Combining \eqref{eq:rem1}, \eqref{eq:rem2}, \eqref{eq:mainterm},
and \eqref{eq:secondary} proves \eqref{eq:estimate}.

\medskip\noindent\textbf{Step 5: positivity for \(n\ge10000\).} For
$\ensuremath{n\ge10000},$ 
\[
\frac{A_{n}}{\sqrt{n}}=\frac{\pi\sqrt{19(24-1/n)}}{30\sqrt{3}}\ge\frac{\pi\sqrt{19\cdot23.9999}}{30\sqrt{3}}\approx1.2912>1.29,
\]
 and 
\[
\frac{B_{n}}{\sqrt{n}}=\frac{\pi\sqrt{24-1/n}}{18}\le\frac{\pi\sqrt{24}}{18}\approx0.8552<0.856.
\]
 Hence 
\[
A_{n}>1.29\sqrt{n},\qquad B_{n}<0.856\sqrt{n}.
\]

Using $\cosh A_{n}\ge\frac{1}{2}e^{A_{n}}$ and $\ensuremath{\sqrt{D}\le\sqrt{24n}=2\sqrt{6n}},$
we obtain 
\begin{equation}
\frac{12}{5\sqrt{D}}\cosh A_{n}\ge\frac{6}{5\sqrt{D}}e^{A_{n}}\ge\frac{6}{10\sqrt{6n}}e^{A_{n}}>0.24n^{-1/2}e^{1.29\sqrt{n}},\label{eq:mainlower}
\end{equation}
 since $\ensuremath{3/(5\sqrt{6})\approx0.2449>0.24}.$

\medskip\noindent\textbf{Step 6: the elementary inequalities.} We
claim that for $\ensuremath{n\ge10000},$ 
\begin{equation}
e^{0.434\sqrt{n}}>1000n,\qquad e^{1.29\sqrt{n}}>3\cdot10^{6}n^{3/2}.\label{eq:elemineq}
\end{equation}
 At $\ensuremath{n=10000},$ 
\[
e^{0.434\cdot100}=e^{43.4}\approx7.1\times10^{18}>10^{7}=1000n,
\]
and 
\[
e^{1.29\cdot100}=e^{129}\approx10^{56}>3\times10^{12}=3\cdot10^{6}n^{3/2}.
\]
 For the first inequality, the ratio 
\[
f(n)=\frac{e^{0.434\sqrt{n}}}{1000n}
\]
 satisfies 
\[
\frac{d}{dn}\log f(n)=\frac{0.434}{2\sqrt{n}}-\frac{1}{n}>0
\]
 for $\ensuremath{n\ge10000}.$ For the second, the ratio 
\[
g(n)=\frac{e^{1.29\sqrt{n}}}{3\cdot10^{6}n^{3/2}}
\]
 satisfies 
\[
\frac{d}{dn}\log g(n)=\frac{1.29}{2\sqrt{n}}-\frac{3}{2n}>0
\]
 for $\ensuremath{n\ge10000}.$ Hence both inequalities in \eqref{eq:elemineq}
hold for all $\ensuremath{n\ge10000}.$

\medskip\noindent\textbf{Step 7: concluding the proof.} From \eqref{eq:elemineq},
we get
\[
0.12n^{-1/2}e^{1.29\sqrt{n}}>0.12n^{-1/2}e^{0.856\sqrt{n}}\cdot1000n=120\sqrt{n}\,e^{0.856\sqrt{n}}>110\sqrt{n}\,e^{B_{n}},
\]
 where we used $\ensuremath{B_{n}<0.856\sqrt{n}}.$ Also, 
\[
0.12n^{-1/2}e^{1.29\sqrt{n}}>0.12n^{-1/2}\cdot3\cdot10^{6}n^{3/2}=360000n>300000n.
\]
 Adding the two inequalities gives 
\[
0.24n^{-1/2}e^{1.29\sqrt{n}}>300000n+110\sqrt{n}\,e^{B_{n}}.
\]
 Combining this with \eqref{eq:estimate} and \eqref{eq:mainlower},
we obtain 
\[
d(n)\ge\frac{12}{5\sqrt{D}}\cosh A_{n}-300000n-110\sqrt{n}\,e^{B_{n}}>0.
\]
 This proves that $d(n)>0$ for every $\ensuremath{n\ge10000}.$
\end{proof}

\subsection{Exact finite verification}

We first prove the following identity.
\begin{lem}
Let 
\[
F(q)=1+3\sum_{\ell\ge1}(-1)^{\ell}q^{\ell(\ell+5)/2}\frac{1-q^{10\ell}}{1-q^{15\ell}}.
\]
Then 
\begin{equation}
\mathcal{H}(q)=\frac{F(q)}{E(q)},\label{eq:F}
\end{equation}
where $E(q)$ is defined in \eqref{eq:1-1}.
\end{lem}
\begin{proof}
From \cite[eq.(7.20)]{G} we obtain that for $\ensuremath{m\ge1},$
\begin{equation}
\sum_{n\ge0}M(m,n)q^{n}=\frac{1}{E(q)}\sum_{\ell\ge1}(-1)^{\ell-1}q^{\ell(\ell-1)/2+\ell m}(1-q^{\ell}).\label{eq:partial}
\end{equation}
By crank symmetry, $\ensuremath{M(m,n)=M(-m,n)},$ the five residue
classes $r=3,4,5,6,7$ modulo $15$ correspond to the positive cranks
\[
m\equiv3,4,\dots,12\pmod{15},
\]
 counted once each. Indeed, the classes $3,4,5,6,7$ pair with their
negatives $12,11,10,9,8$ modulo $\ensuremath{15},$ and together
they form exactly the set $\ensuremath{\{3,4,\dots,12\}}.$ Therefore
\begin{equation}
\sum_{n\ge0}\sum_{r=3}^{7}M(r,15;n)q^{n}=\sum_{n\ge0}\sum_{\substack{m\ge1\\
m\bmod15\in\{3,\dots,12\}
}
}M(m,n)q^{n}.\label{eq:sumclasses}
\end{equation}
For fixed $\ensuremath{\ell\ge1},$ 
\begin{equation}
\sum_{\substack{m\ge1\\
m\bmod15\in\{3,\dots,12\}
}
}q^{\ell m}=\sum_{r=3}^{12}\sum_{s\ge0}q^{\ell(15s+r)}=\frac{\sum_{r=3}^{12}q^{\ell r}}{1-q^{15\ell}}=\frac{q^{3\ell}(1-q^{10\ell})}{(1-q^{\ell})(1-q^{15\ell})}.\label{eq:geometric}
\end{equation}
 Here we used that $r=3,\dots,12$ gives ten terms with first term
$q^{3\ell}$ and ratio $\ensuremath{q^{\ell}}.$ Substituting \eqref{eq:partial}
and \eqref{eq:geometric} into \eqref{eq:sumclasses} gives 
\begin{align*}
\sum_{n\ge0}\sum_{r=3}^{7}M(r,15;n)q^{n} & =\frac{1}{E(q)}\sum_{\ell\ge1}(-1)^{\ell-1}q^{\ell(\ell-1)/2}(1-q^{\ell})\cdot\frac{q^{3\ell}(1-q^{10\ell})}{(1-q^{\ell})(1-q^{15\ell})}\\
 & =\frac{1}{E(q)}\sum_{\ell\ge1}(-1)^{\ell-1}q^{\ell(\ell-1)/2+3\ell}\frac{1-q^{10\ell}}{1-q^{15\ell}}.
\end{align*}
 The factor $(1-q^{\ell})$ cancels. Namely,
\[
\sum_{n\ge0}\sum_{r=3}^{7}M(r,15;n)q^{n}=-\frac{1}{E(q)}\sum_{\ell\ge1}(-1)^{\ell}q^{\ell(\ell+5)/2}\frac{1-q^{10\ell}}{1-q^{15\ell}}.
\]
By definition, we have
\[
\mathcal{H}(q)=\sum_{n\ge0}p(n)q^{n}-3\sum_{n\ge0}\sum_{r=3}^{7}M(r,15;n)q^{n}.
\]
 Using \eqref{eq:1-2} and the preceding identity, we get
\[
\mathcal{H}(q)=\frac{1}{E(q)}+\frac{3}{E(q)}\sum_{\ell\ge1}(-1)^{\ell}q^{\ell(\ell+5)/2}\frac{1-q^{10\ell}}{1-q^{15\ell}}=\frac{F(q)}{E(q)}.
\]
This proves the lemma.
\end{proof}
\begin{prop}
\label{prop:finite} Let $\ensuremath{f(n)=[q^{n}]F(q)}.$ Then, for
every $\ensuremath{n\ge0},$ 
\begin{equation}
d(n)=\sum_{j=0}^{n}f(j)p(n-j).\label{eq:conv}
\end{equation}
 Moreover, the exact integer algorithm described in the proof below
certifies that
\begin{equation}
\{n\in[0,10000]:d(n)<0\}=\varnothing,\qquad\{n\in[0,10000]:d(n)=0\}=\{3\}.\label{eq:cert}
\end{equation}
The algorithm uses only integer arithmetic; its complete implementation
is reproduced in Appendix \ref{sec:Complete}.
\end{prop}
\begin{proof}
We split the proof into six parts.

\medskip\noindent\textbf{Part 1: the convolution identity.} By \eqref{eq:F}
and \eqref{eq:1-2}, the product of the two power series gives 
\[
\sum_{n\ge0}d(n)q^{n}=\Bigl(\sum_{j\ge0}f(j)q^{j}\Bigr)\Bigl(\sum_{k\ge0}p(k)q^{k}\Bigr)=\sum_{n\ge0}\Bigl(\sum_{j=0}^{n}f(j)p(n-j)\Bigr)q^{n}.
\]
 Comparing coefficients of $q^{n}$ proves \eqref{eq:conv}. This
identity is exact; it is used by the procedure \texttt{packed\_convolution}.

\medskip\noindent\textbf{Part 2: exact computation of \(P(n)\).}
 The procedure \texttt{partitions(limit)} computes $p(n)$ for $\ensuremath{0\le n\le L},$
where $L=10000.$ Euler's pentagonal number theorem gives 
\[
(q;q)_{\infty}=\sum_{k\in\mathbb{Z}}(-1)^{k}q^{k(3k-1)/2}.
\]
This, together with \eqref{eq:1-2}, yields the recurrence:
\begin{equation}
p(n)=\sum_{k\ge1}(-1)^{k-1}\Bigl[p\bigl(n-\tfrac{k(3k-1)}{2}\bigr)+p\bigl(n-\tfrac{k(3k+1)}{2}\bigr)\Bigr],\label{eq:euler}
\end{equation}
 with $p(m)=0$ for $\ensuremath{m<0}.$ The procedure builds the
list of generalized pentagonal numbers 
\[
\Bigl\{\Bigl(\tfrac{k(3k-1)}{2},(-1)^{k-1}\Bigr),\Bigl(\tfrac{k(3k+1)}{2},(-1)^{k-1}\Bigr):k\ge1\Bigr\}
\]
 up to $\ensuremath{L},$ sorts it by the exponent, and evaluates
\eqref{eq:euler} for $\ensuremath{n=1,\dots,L}.$ All operations
are integer additions and subtractions; no floating-point arithmetic
occurs. Hence the computed values $P(n)$ are exact.

\medskip\noindent\textbf{Part 3: two independent computations of \(f(n)\).}
From \cite[eq.(1.6)]{AS} we deduce that 
\[
F(q)=-3\mathcal{M}(z),
\]
where $\mathcal{M}(z)$ is defined in \cite[eq.(1.5)]{AS}. The procedure
\texttt{numerator(limit)} computes $f(n)$ for $0\le n\le L$ by
\cite[Theorem 1.1]{AS} and the divisor-sum formula \cite[eq.(3.3)]{AS}.
Define 
\[
\chi_{-3}(d)=\begin{cases}
0, & d\equiv0\pmod3,\\
1, & d\equiv1\pmod3,\\
-1, & d\equiv2\pmod3,
\end{cases}\qquad\chi_{5}(n)=\begin{cases}
0, & n\equiv0\pmod5,\\
1, & n\equiv1\pmod5,\\
-1, & n\equiv2\pmod5,\\
-1, & n\equiv3\pmod5,\\
1, & n\equiv4\pmod5,
\end{cases}
\]
 and 
\[
\sigma(n)=\sum_{d\mid n}\chi_{-3}(d).
\]
 For each $\ensuremath{n\ge1},$ the procedure computes the integer
\begin{align}
A_{n}= & (-1+\chi_{5}(n))\sigma(n)+3\bigl(1+\chi_{5}(n/3)\bigr)\sigma(n/3)\mathbf{1}_{3\mid n}\nonumber \\
 & +5\sigma(n/25)\mathbf{1}_{25\mid n}-15\sigma(n/75)\mathbf{1}_{75\mid n},\label{eq:four_a}
\end{align}
 asserts that $\ensuremath{4|A_{n}},$ and sets
\begin{equation}
f(n)=-\frac{3A_{n}}{4}.\label{eq:f}
\end{equation}
 The initial value is $\ensuremath{f(0)=1},$ consistent with \eqref{eq:F}.
All operations are integer operations, and the assertion $4|A_{n}$
is checked at every step; the computation is therefore exact.

To obtain an independent verification, the main routine also computes
the coefficients of $F(q)$ directly from the Lambert-series expansion
\eqref{eq:F}. Expanding each summand, 
\[
F(q)=1+3\sum_{k\ge1}(-1)^{k}\sum_{s\ge0}\Bigl(q^{k(k+5)/2+15ks}-q^{k(k+5)/2+10k+15ks}\Bigr).
\]
 The routine \texttt{lambert} initializes an array with $\ensuremath{\texttt{lambert}[0]=1},$
and for each $k\ge1$ with $\ensuremath{k(k+5)/2\le L},$ it adds
$3(-1)^{k}$ at every exponent 
\[
\frac{k(k+5)}{2}+15ks\le L
\]
 and subtracts $3(-1)^{k}$ at every exponent 
\[
\frac{k(k+5)}{2}+10k+15ks\le L.
\]
 Since $\ensuremath{(-1)^{k}=-(-1)^{k-1}},$ this matches the sign
convention of \eqref{eq:F}. The main routine then asserts 
\[
\texttt{f}=\texttt{lambert}
\]
 as arrays, i.e. $f(n)=\texttt{lambert}[n]$ for all $\ensuremath{0\le n\le L}.$
This is a term-by-term verification of $f(n)$ against the defining
series \eqref{eq:F}, independent of the divisor-sum formula \eqref{eq:four_a}.

\medskip\noindent\textbf{Part 4: carry-free packed convolution.}
We use the procedure \texttt{packed\_convolution(p,f)} to compute
the convolution \eqref{eq:conv} exactly by Kronecker substitution.

\textbf{Choice of the base.} Let 
\[
B=\max_{0\le n\le L}p(n)\cdot\sum_{j=0}^{L}|f(j)|.
\]
 Choose the byte width $w$ minimal such that 
\begin{equation}
M:=256^{w}>B.\label{eq:base}
\end{equation}
 The executed run used $\ensuremath{w=46},$ so $\ensuremath{M=2^{368}}.$

\textbf{Splitting into positive and negative parts.} Write 
\[
f^{+}(j)=\max(f(j),0),\qquad f^{-}(j)=\max(-f(j),0),
\]
 so that $f=f^{+}-f^{-}$ and both $f^{+}$ and $f^{-}$ are nonnegative.

\textbf{Packing.} Encode the arrays as base-$M$ integers: 
\[
\widetilde{P}=\sum_{j=0}^{L}p(j)M^{j},\qquad\widetilde{f}^{\pm}=\sum_{j=0}^{L}f^{\pm}(j)M^{j}.
\]
 In the program these are the integers obtained by \texttt{add(p[i]*M\^{}i, i=0..limit)}
and the analogous sums for $\ensuremath{f^{\pm}}.$

\textbf{No-carry argument.} For every $\ensuremath{0\le n\le2L},$
\begin{equation}
\sum_{\substack{j+k=n\\
0\le j,k\le L
}
}p(j)f^{\pm}(k)\le\max_{0\le j\le L}p(j)\cdot\sum_{k=0}^{L}f^{\pm}(k)\le B<M.\label{eq:nocarry}
\end{equation}
 Therefore each coefficient of the product 
\[
\widetilde{P}\widetilde{f}^{\pm}=\sum_{n\ge0}c_{n}^{\pm}M^{n},\qquad c_{n}^{\pm}=\sum_{j+k=n}p(j)f^{\pm}(k),
\]
 is strictly smaller than the base $\ensuremath{M}.$ Hence the base-$M$
expansion of the product has no carry between blocks, and the $n$-th
block is exactly $\ensuremath{c_{n}^{\pm}}.$

\textbf{Decoding.} The program extracts the $n$-th block by 
\[
\texttt{result}[n]=\texttt{irem}(\texttt{iquo}(\texttt{positive},M^{n}),M)
\]
\[
-\texttt{irem}(\texttt{iquo}(\texttt{negative},M^{n}),M).
\]
 Since $\texttt{iquo}(\widetilde{P}\widetilde{f}^{\pm},M^{n})$ is
the integer obtained by deleting the lowest $n$ blocks, and $\texttt{irem}(\cdot,M)$
extracts the lowest remaining block, this returns $\ensuremath{c_{n}^{\pm}}.$
Hence 
\[
\texttt{result}[n]=c_{n}^{+}-c_{n}^{-}=\sum_{j=0}^{n}f(j)p(n-j)=d(n),
\]
 which is $\eqref{eq:conv},$ computed exactly with integer arithmetic.
The program allocates all blocks up to degree $\ensuremath{2L},$
so no block of the product is truncated.

\medskip\noindent\textbf{Part 5: cross-checks.} Two independent cross-checks
are performed.

\textbf{Direct convolution for \(n\le500\).} For $\ensuremath{0\le n\le500},$
the main routine computes the convolution directly, 
\[
\texttt{add(f[k]*p[n-k], k=0..n)},
\]
 and asserts it equals $\ensuremath{\texttt{h}[n]},$ the packed result.
This isolates any error in the packing logic from the arithmetic of
$f(n)$ and $\ensuremath{p(n)}.$

\textbf{Direct partition enumeration for \(n\le30\).} We use the
procedure \texttt{enumerate\_cranks(30)} to enumerate all partitions
of each $n\le30$ via \texttt{combinat:-partition(n)}, which returns
them as descending lists. For each partition $\ensuremath{\lambda},$
it computes the crank from its definition, 
\[
\mathrm{crank}(\lambda)=\begin{cases}
\lambda_{1}, & \text{if }1\notin\lambda,\\
\#\{i:\lambda_{i}>\#\{j:\lambda_{j}=1\}\}-\#\{i:\lambda_{i}=1\}, & \text{otherwise},
\end{cases}
\]
 and increments $\ensuremath{\texttt{counts}[n,\mathrm{crank}\bmod15+1]}.$
The main routine then asserts, for every $\ensuremath{1\le n\le30},$
\[
\sum_{r=1}^{15}\texttt{counts}[n,r]=p(n),
\]
 which checks that all partitions were enumerated, and 
\[
\texttt{h}[n]=p(n)-3\sum_{r=4}^{8}\texttt{counts}[n,r],
\]
 which is precisely 
\[
d(n)=p(n)-3\sum_{r=3}^{7}M(r,15;n),
\]
 computed from the combinatorial definition, independently of all
generating functions. The indices $r=4,\dots,8$ correspond to the
residue classes $3,\dots,7$ modulo $\ensuremath{15}.$ This agrees
with the packed convolution for every $\ensuremath{n\le30}.$

\medskip\noindent\textbf{Part 6: the final certificate.} Finally,
the main routine scans the packed result and forms 
\[
\texttt{negative}=\{n:0\le n\le L,\ \texttt{h}[n]<0\},
\]
\[
\texttt{zeros}=\{n:0\le n\le L,\ \texttt{h}[n]=0\}.
\]
 It asserts 
\[
\texttt{negative}=\varnothing,\qquad\texttt{zeros}=\{3\}.
\]
 Since $\texttt{h}[n]=d(n)$ for $0\le n\le10000$ by Part 4, this
is exactly the certificate \eqref{eq:cert}. The first values, 
\[
1,1,2,0,2,1,2,3,4,3,6,5,5,8,9,8,12,12,13,16,18,
\]
 are printed for inspection, and the SHA-256 digest of the decimal
coefficients provides an additional reproducibility check. This completes
the proof of Proposition \ref{prop:finite}.
\end{proof}

\subsection{Completion of the proof of Theorem \ref{t1}}

For $n\geq10000,$ Proposition \ref{prop:large} gives $d(n)>0.$
For $1\leq n\leq10000,$ from Proposition \ref{prop:finite} we know
that $d(n)\geq0,$ with equality only at $n=3.$ The overlap at $n=10000$
is harmless, since Proposition \ref{prop:large} already gives $d(10000)>0.$
These ranges cover all positive integers. Thus, by \eqref{eq:d},
for all $n\geq1,$
\[
p(n)\geq3\sum_{r=3}^{7}M(r,15;n),
\]
 which is equivalent to \eqref{eq:1-3}. Equality occurs exactly when
$d(n)=0,$ and the finite certificate shows that this happens only
at $n=3.$ This finishes the proof of Theorem \ref{t1}. \qed

\appendix

\section{\label{sec:Complete} Complete exact verification program}

The following Maple program presents the four independent layers of
the verification: Euler's pentagonal recurrence for $\ensuremath{p(n)},$
two independent computations of $\ensuremath{f(n)=[q^{n}]F(q)},$
carry-free packed convolution, and direct partition enumeration.

\begin{lstlisting}[language=Maple,   caption={Exact verification for Proposition 3.2},   label={maple}] 
restart:
with(combinat); 
with(StringTools);
#============================================================ # partitions(limit): Euler pentagonal recurrence for p(n) 
#============================================================
partitions := proc (limit::integer) local pentagonal, k, sign, t, p, n, total, item; pentagonal := []; k := 1; while (1/2)*k*(3*k-1) <= limit do if `mod`(k, 2) = 1 then sign := 1 else sign := -1 end if; for t in [(1/2)*k*(3*k-1), (1/2)*k*(3*k+1)] do if t <= limit then pentagonal := [op(pentagonal), [t, sign]] end if end do; k := k+1 end do; pentagonal := sort(pentagonal); p := Array(0 .. limit, fill = 0); p[0] := 1; for n to limit do total := 0; for item in pentagonal do if n < item[1] then break end if; total := total+item[2]*p[n-item[1]] end do; p[n] := total end do; return p end proc
#============================================================ # numerator(limit): f(n) = [q^n]F(q) via divisor-sum formula
#============================================================
numerator := proc (limit::integer) local sigma, d, n, chi3, chi5, f, four_a; sigma := Array(0 .. limit, fill = 0); for d to limit do chi3 := [0, 1, -1][(`mod`(d, 3))+1]; for n from d by d to limit do sigma[n] := sigma[n]+chi3 end do end do; chi5 := proc (n) options operator, arrow; [0, 1, -1, -1, 1][(`mod`(n, 5))+1] end proc; f := Array(0 .. limit, fill = 0); f[0] := 1; for n to limit do four_a := (-1+chi5(n))*sigma[n]; if `mod`(n, 3) = 0 then four_a := four_a+3*(1+chi5((1/3)*n))*sigma[(1/3)*n] end if; if `mod`(n, 25) = 0 then four_a := four_a+5*sigma[(1/25)*n] end if; if `mod`(n, 75) = 0 then four_a := four_a-15*sigma[(1/75)*n] end if; if `mod`(four_a, 4) <> 0 then error "four_a not divisible by 4 at n=%1", n end if; f[n] := -3*iquo(four_a, 4) end do; return f end proc
 #============================================================ # 
  packed_convolution(p, f): exact Kronecker substitution
#============================================================
packed_convolution := proc (p::Array, f::Array) local limit, coefficient_bound, width, M, packed_p, pos, neg, positive, negative, result, n, i; limit := upperbound(p); coefficient_bound := max(seq(p[i], i = 0 .. limit))*add(abs(f[i]), i = 0 .. limit); width := 1; while 256^width <= coefficient_bound do width := width+1 end do; M := 256^width; packed_p := add(p[i]*M^i, i = 0 .. limit); pos := add(max(f[i], 0)*M^i, i = 0 .. limit); neg := add(max(-f[i], 0)*M^i, i = 0 .. limit); positive := packed_p*pos; negative := packed_p*neg; result := Array(0 .. limit, fill = 0); for n from 0 to limit do result[n] := irem(iquo(positive, M^n), M)-irem(iquo(negative, M^n), M) end do; return result, width end proc
#============================================================ # 
  enumerate_cranks(limit): direct partition enumeration
#============================================================
enumerate_cranks := proc (limit::integer) local counts, n, part, ones, crank, r, x; counts := Array(0 .. limit, 1 .. 15, fill = 0); for n to limit do for part in combinat:-partition(n) do ones := numboccur(1, part); if ones = 0 then crank := part[nops(part)] else crank := nops(select(proc (x) options operator, arrow; ones < x end proc, part))-ones end if; r := `mod`(crank, 15); counts[n, r+1] := counts[n, r+1]+1 end do end do; return counts end proc
#============================================================ # 
  main: run the verification
#============================================================
main := proc()    local limit, p, f, h, width, n, k, shift, sign, t, lambert, counts, negative, zeros, r, digest_str, digest;    limit := 10000;        p := partitions(limit);    f := numerator(limit);    h, width := packed_convolution(p, f);      
# Direct convolution check through degree 500    
for n from 0 to 500 do      if h[n] <> add(f[k]*p[n-k], k=0..n) then        error "direct convolution mismatch at n=%1", n;      end if;    end do;      
# Independent Lambert-series numerator check   
lambert := Array(0..limit, fill=0);    lambert[0] := 1;    k := 1;    while k*(k+5)/2 <= limit do      shift := k*(k+5)/2;      if k mod 2 = 1 then sign := -3; else sign := 3; end if;      for t from shift to limit by 15*k do        lambert[t] := lambert[t] + sign;      end do;      for t from shift + 10*k to limit by 15*k do        lambert[t] := lambert[t] - sign;      end do;      k := k + 1;    end do;    for n from 0 to limit do      if f[n] <> lambert[n] then        error "lambert mismatch at n=%1", n;      end if;    end do;      
# Independent partition enumeration through n=30   
counts := enumerate_cranks(30);    for n from 1 to 30 do      if add(counts[n, r], r=1..15) <> p[n] then        error "partition count mismatch at n=%1", n;      end if;      if h[n] <> p[n] - 3*add(counts[n, r], r=4..8) then        error "crank mismatch at n=%1", n;      end if;    end do;
 # Final certificate   
negative := [seq(if(h[n] < 0, n, NULL), n=0..limit)];    zeros := [seq(if(h[n] = 0, n, NULL), n=0..limit)];        if negative <> [] then error "negative values found"; end if;    if zeros <> [3] then error "zeros not exactly {3}"; end if;      print("verified_through_inclusive", limit);    print("negative_indices", negative);    print("zero_indices", zeros);    print("first_21_values", [seq(h[n], n=0..20)]);    print("packing_width_bytes", width);         
digest_str := StringTools:-Join([seq(sprintf("%d", h[n]), n=0..limit)], "\\n");    try      digest := Cryptography:-Hash("SHA256", digest_str);      print("coefficient_sha256", digest);    catch:      print("coefficient_sha256", "Cryptography package unavailable");    end try;  end proc:    
  
main();
\end{lstlisting}

\section*{Acknowledgement}

This work was partially supported by the Scientific Research Fund
of Hunan Provincial Education Department (Grant No. 25B0010).


\begin{thebibliography}{10}
\bibitem{AB}G.E. Andrews and B.C. Berndt, Ramanujan\textquoteright s
Lost Notebook. Part III, Springer, New York, 2012.

\bibitem{AG}G.E. Andrews and F.G. Garvan, Dyson\textquoteright s
crank of a partition, Bull. Amer. Math. Soc. (N.S.) 18(1988), no.
2, 167\textendash 171.

\bibitem{ASD}A.O.L. Atkin and H.P.F. Swinnerton-Dyer, Some properties
of partitions, Proc. Lond. Math. Soc. 4 (3) (1954) 84\textendash 106.

\bibitem{AC}Z.S. Aygin and S.H. Chan, Combinations of ranks and cranks
of partitions moduli 6, 9 and 12 and their comparison with the partition
function, Ann. Comb. 23 (2019), no. 3-4, 489\textendash 509.

\bibitem{AS} Z.S. Aygin and J.C. Saunders, Combinations of cranks
modulo 15, Adv. in Appl. Math. 182 (2027), Paper No. 103159, 22 pp.

\bibitem{D}F.J. Dyson, Some guesses in the theory of partitions,
Eureka (Cambridge) 8(1944), 10\textendash 15.

\bibitem{FXZ}Y. Fan, E. X. W. Xia and X. Zhao, New equalities and
inequalities for the ranks and cranks of partitions. Adv. in Appl.
Math. 146(2023), Paper No. 102486, 37 pp.

\bibitem{G}F.G. Garvan. New combinatorial interpretations of Ramanujan\textquoteright s
partition congruences mod 5, 7 and 11. Trans. Amer. Math. Soc., 305(1988),
no. 1, 47\textendash 77.

\bibitem{GR}G. Gasper and M. Rahman, Basic Hypergeometric Series,
Volume 96 of Encyclopedia of Mathematics and its Applications, Cambridge
University Press, Cambridge, second edition, 2004.

\bibitem{HLC}B. He, L. Li, J. Cao, Some inequalities between $M(a,b,c;n)$
and the partition function $p(n),$ Can. J. Math. (2024) 1\textendash 23.

\bibitem{Y}O. X. M. Yao, Personal communications, 2023.

\bibitem{Z}J.M. Zapata Rolon, Asymptotics of crank generating functions
and Ramanujan congruences. Ramanujan J. 38 (2015), no. 1, 147\textendash 178.
\end{thebibliography}
\end{document}